\documentclass[12pt, a4paper]{amsart}
\usepackage{amsmath, amsthm, amstext, amsbsy, amssymb}
\usepackage{mathrsfs}

\usepackage[backend=biber, style=alphabetic, sorting=nyt, nohashothers=true, maxbibnames=99, maxalphanames=99, giveninits=true, isbn=false, doi=false]{biblatex}
\usepackage{xcolor}                 
\usepackage[shortlabels]{enumitem} 

\usepackage[a4paper, margin=2.5cm]{geometry}

\usepackage{hyperref} 				
\hypersetup{						
	colorlinks=true,
	linkcolor=blue,
	citecolor=red,
}

\allowdisplaybreaks[1]		   			

\newtheorem{lem}{Lemma}
\newtheorem{thrm}{Theorem}

\newtheorem*{thrm*}{Theorem}

\newtheorem{crl}{Corollary}

\theoremstyle{definition}  

\renewcommand{\le}{\leqslant}
\renewcommand{\ge}{\geqslant}

\let\intt\int
\renewcommand{\int}{\intt\limits}

\newcommand{\C}{\mathbb{C}} 						
\newcommand{\R}{\mathbb{R}}		                    
\newcommand{\Z}{\mathbb{Z}}	 					    

\newcommand{\cG}{\mathcal{G}}

\renewcommand{\a}{\alpha}									
\renewcommand{\b}{\beta}									
\newcommand{\g}{\gamma}						                
\newcommand{\G}{\Gamma}		                                
\newcommand{\de}{\delta}									
\newcommand{\De}{\Delta}					                
\newcommand{\e}{\varepsilon}								
\renewcommand{\l}{\lambda}									
\renewcommand{\L}{\Lambda}									
\let\originalnu\nu											
\renewcommand{\nu}{\originalnu} 					        
\newcommand{\f}{\varphi}									

\renewcommand{\Re}{\operatorname{Re}}		    	

\newcommand{\oT}{\operatorname{T}}
\newcommand{\oF}{\operatorname{F}}
\newcommand{\ind}{\operatorname{ind}}

\title[]
{Density characterizes Gabor frames only for Gaussian windows}

\author{Yurii Belov}
\address{
Department of Mathematics and Computer Science, St. Petersburg State University, 14th Line 29b, Vasilyevsky Island, St. Petersburg, Russia, 199178
}
\email{j\_b\_juri\_belov@mail.ru}

\author{Mikhail Mironov}
\address{
Univ Gustave Eiffel, Univ Paris Est Créteil, CNRS, LAMA UMR8050 F-77447 Marne-la-Vallée, France
}
\email{mikhail.mironov2@univ-eiffel.fr}



\begin{document}

\begin{abstract} 

We show that the only windows with continuous Zak transform that permit a complete description of Gabor frames in terms of planar density are the Gaussians.
Specifically, for a non-Gaussian window, we construct a finite union of square lattices that has supercritical density but does not yield a Gabor frame.

\end{abstract} 

\maketitle

\section{Introduction}
    Let $g \in L^2(\R)$ be an arbitrary window function. For any separated set $\L$ in the time-frequency plane $\R \times \R$ we consider \emph{a Gabor system}
    \begin{equation*}
        \cG (g, \L) = \left( e^{2 \pi i y t} g(t - x) \right)_{(x, y) \in \L}.
    \end{equation*}
    We say that $\cG(g, \L)$ is \emph{a Gabor frame} if there exist two constants $0 < A \le B < \infty$ such that
    \begin{equation} \label{eq: frame ineq}
        A \| f \|_{L^2(\R)} \le \sum_{(x, y) \in \L} \left| \left\langle f, e^{2 \pi i y t} g(t - x) \right\rangle_{L^2(\R)} \right|^2 \le B \| f \|_{L^2(\R)}, \quad f \in L^2(\R).
    \end{equation}
    Describing Gabor frames is one of the most important problems in Gabor analysis. Despite that, even for rectangular lattices $\L = \a \Z \times \b \Z, \ \a, \b > 0$ only some results for certain windows or classes of windows are known, see, e.g., \cite{jans, dai2016abc, belov2023gabor, dai2024frame, pont2026gabor}. Considerably less is known about the semi-regular case $\L = \oT \times \b \Z$, see, e.g., \cite{grochenig2018sampling, grochenig2020sharp, HypCh}; and very little is known about general Cartesian products $\L = \oT \times \oF$, see \cite{BELOV2022101, gagnaire2026quantitative}. The only window (up to metaplectic transforms) for which the description of Gabor frames is known for arbitrary $\L \subset \R^2$ is the Gaussian $g(t) = e^{-\pi t^2}$. This is the celebrated theorem of Lyubarskii, and Seip and Wallst\'en \cite{lyubarskii1992frames, SeipBargFock, SeipBargFock2}. In this case a separated set $\L$ yields a Gabor frame if and only if \emph{the lower uniform Beurling density} of $\L$
    \begin{equation*}
        D^-(\L) = \liminf_{R \to \infty} \inf_{z \in \R^2} \frac{\sharp \left\{ \l \in \L: \: \l \in z + [0, R]^2 \right\}}{R^2}
    \end{equation*}
    is strictly supercritical, i.e., $D^-(\L) > 1$.
    Moreover, by the non-uniform Balian--Low theorem of Ascensi, Feichtinger and Kaiblinger \cite[Theorem 1.5]{ascensi2014dilation}, the density condition $D^-(\L) > 1$ is necessary for every window from the Feichtinger algebra $M^1(\R)$. 
    \subsection{Main result}
        In the present paper we show that the only window with a continuous Zak transform for which the density condition $D^-(\L) > 1$ is sufficient is the Gaussian. 

        It is worth mentioning that a similar question concerning the zeros of the ambiguity function has a different answer.
        Gr\"ochenig, Jaming and Malinnikova \cite[Example 5]{grochenig2020zeros} constructed non-Gaussian Schwartz functions whose ambiguity functions are nowhere vanishing.

        We recall the definition of \emph{the Zak transform} of $g$:
        \begin{equation*}
            Zg(s, t) = Z_1g(s, t) = \sum_{n \in \Z} g(s + n)e^{- 2 \pi i n t}.
        \end{equation*}
        For its basic properties, we refer the reader to \cite[Chapter 8]{grochenig2001foundations}.
        \begin{thrm} \label{thrm: Frame by density = Gaussian}
            Let $g \in L^2(\R)$ be a nonzero window with a continuous Zak transform $Zg$. 
            The following conditions are equivalent:
            \begin{enumerate}
                \item \label{cond: 1} For any separated set $\L \subset \R^2$, the Gabor system $\cG (g, \L)$ is a frame if and only if $D^-(\L) > 1$; 
                \item \label{cond: 2} The window $g(t)$ is of Gaussian-type, i.e., there are $a, b, C \in \C$ such that $C \ne 0$, $\Re a > 0$ and 
                \begin{equation*}
                    g(t) = Ce^{-at^2 + bt}, \quad t \in \R.
                \end{equation*} 
            \end{enumerate}
        \end{thrm}
        \begin{crl}
            The density alone cannot characterize Gabor frames for any non-Gaussian continuous rapidly decaying window, e.g., a window $g$ that belongs to the Wiener amalgam space 
            \begin{equation*}
                \| g \|_{W_0} = \sum_{k \in \Z} \sup_{t \in [k, k+1]} |g(t)| < \infty.
            \end{equation*}
        \end{crl}
        In particular, we obtain a negative answer to the hyperbolic secant conjecture of Baranov and the first author \cite[p.4]{HypCh}. 
        
        It should be noted that in higher dimensions the situation is very different. Recently, de Dios Pont, Liehr and Taylor \cite[Theorem 1.1]{pont2026existence} showed that in every dimension $d > 1$ there exists a lattice $\L \subset \R^{2d}$ of supercritical density such that $\cG(g,\L)$ fails to be a frame simultaneously for every window $g \in L^2(\R^d)$ with a continuous Zak transform.

    \subsection{Proof of Theorem \ref{thrm: Frame by density = Gaussian}}
    
        The positive direction \eqref{cond: 2}$\implies$\eqref{cond: 1} follows from the classical density theorem of Lyubarskii, Seip and Wallst\'en. Thus, we will be proving the other direction. In fact, we will prove the following theorem.
    
        \begin{thrm} \label{thrm: Not Gaussian -> Example}
            Suppose $g \in L^2(\R)$ with a continuous Zak transform is not of the form $Ce^{-at^2+bt}$ with $a, b, C \in \C$ and $\Re a > 0$.
            Then for sufficiently large integers $M$, there exist $M^2+2$ points $z_1, \ldots, z_{M^2 + 2} \in \R^2$ distinct modulo $M  \Z^2$ such that
            \begin{equation*}
                \G = \bigcup_{j = 1}^{M^2 + 2} \left( -z_j + M \Z^2 \right)
            \end{equation*}
            fails to yield a Gabor frame with window $g$. 
        \end{thrm}
        To prove Theorem \ref{thrm: Frame by density = Gaussian} it remains to notice that $D^-(\G) = 1 + 2/M^2 > 1$.

        Related examples of periodic sets of supercritical density that fail to yield Gabor frames for even/odd windows under decay assumptions were recently constructed by Ulanovskii and Zlotnikov \cite{ulanovskii2026periodic}. 

    \subsection*{Disclosure of AI use} 
    An initial version of the main theorem and its proof was developed by ChatGPT Astra 6.3 in the course of a discussion with the second author. Having studied and verified the proof, the authors subsequently generalized the result to its present form, using the same model to explore ideas and assist with certain computations. ChatGPT was also used for proofreading and bibliographic verification.

    The final text was entirely written by the authors, who have independently verified all mathematical arguments and take full responsibility for its contents.

\section{Sketch of the proof}
    For the sketch let us think of $g$ as smooth and rapidly decaying, e.g., a Schwartz window; we fix $g$.

    \subsection{Main idea}
        Put $N = M^2$, where we have yet to put a lower bound for $M > 1$.
        Let us consider an arbitrary vector $(c_1, \ldots, c_N) \in \C^N$ and extend it to an $N$-periodic sequence $(c_k)_{k \in \Z}$ that yields a measure
        \begin{equation*}
            \mu_c = \sum_{k \in \Z} c_k \de_{k/M}.
        \end{equation*}
        This measure clearly belongs to the modulation space $M^{\infty}(\R)$.
        Therefore, by \cite[Theorem 5.1]{grochenig2015deformation}, to show that $\G$ does not yield a frame, it is sufficient to find such nonzero $c \in \C^N$ that \emph{the Gabor transform} of $\mu_c$
        \begin{equation*}
            V_g \mu_c (x, y) = \int_{\R} \overline{g(t - x)} e^{-2 \pi i y t} d \mu_c (t)
        \end{equation*}
        vanishes on $\G$.
    
        The main property of the Gaussian window is that $\overline{V_g f(x, y)}$ is, up to a nowhere-vanishing continuous factor, analytic in $z = x + iy$. 
        This analytic function is the Bargmann transform, see \cite[Section 3.4]{grochenig2001foundations}.
        We claim that for any other window we can find such a $c \in \C^N$ that $\overline{V_g \mu_c}$ fails to be analytic in such a way that the density of its zeros becomes strictly greater than $1$. 
        To this end, let us consider a slightly more convenient function 
        \begin{equation*}
            F_c(z) = F_c(x,y) = \overline{V_g \mu_{\bar c}(-x, -y)}, \quad z = x + iy \in \C,
        \end{equation*}
        so that
        \begin{equation} \label{eq: F_c definition}
            F_c(x, y) = \sum_{k \in \Z} c_k g(k/M + x) e^{-2 \pi i y k/M}, \quad x,y \in \R.
        \end{equation}
        This function is smooth for a Schwartz window $g$. For a general window we will have to use the continuity of $Zg$.  
        
        The reason to choose $\mu_c$ in this specific way is to guarantee \emph{the quasi-periodicity} for $F_c$:
        \begin{equation} \label{eq: F_c periodic}
            F_c(x + M, y) = F_c(x, y) e^{2 \pi i y M}, \qquad F_c(x, y + M) = F_c(x, y).
        \end{equation}
        In particular, the zeros of $F_c$ are $M \Z^2$-periodic. Therefore, to get $F_c$ to vanish on $-\G$ it is now sufficient to find $z_1, \ldots, z_{N + 2}$ distinct modulo $M \Z^2$ such that $F_c(z_1) = \ldots = F_c(z_{N+2}) = 0$. We will show how this can be done exactly for non-Gaussian $g$. 

    \subsection{The argument principle}
        First, if the zeros of $F_c$ are not isolated, then we can find not just $N + 2$ but any finite number of points $z_j$ distinct modulo $M \Z^2$. Note that this cannot happen for the Gaussian as $F_c$ differs from an entire function by a nowhere-vanishing factor.
    
        Now, suppose the zeros of $F_c$ are isolated. For a general $c \in \C^N$, we expect them to be regular, meaning that $d F_c$ is never degenerate at zeros. Thus, what we need to do is to count the number of zeros inside $[0, M]^2$, where we shift this square if necessary to avoid zeros on the boundary. If $F_c$ were analytic (or analytic times a nowhere-vanishing function as is the case for the Gaussian) the obvious way to count the zeros would be the argument principle. That is, the number of zeros inside $[0, M]^2$ is
        \begin{equation*}
            \frac{1}{2 \pi} \De \arg_{\partial [0, M]^2} F_c.
        \end{equation*}
        The quasi-periodicity \eqref{eq: F_c periodic} implies that the only change in the argument that is not canceled on this contour is provided by the factor $e^{2 \pi i y M}$. In other words,
        \begin{equation*}
            \frac{1}{2 \pi} \De \arg_{\partial [0, M]^2} F_c = \frac{1}{2 \pi} \De \arg_{[M, M + i M]} e^{2 \pi  i y M} = M^2.
        \end{equation*}
        We arrive at the expected conclusion that for the Gaussian the number of zeros inside $[0, M]^2$ is $M^2$, and so the density of zeros of $F_c$ is $1$. Note that we did not use analyticity in any way to show
        \begin{equation*}
            \frac{1}{2 \pi} \De \arg_{\partial [0, M]^2} F_c = M^2.
        \end{equation*}
        So, what changes when we consider a non-Gaussian window $g$? The main difference is that even if the zeros are regular, $F_c$ can be almost anti-analytic around some of them. In other words, the index of some zeros can be $-1$ instead of $1$ as is the case for analytic functions. In this case the argument principle gives us
        \begin{equation*}
            n_+ - n_- = \frac{1}{2 \pi} \De \arg_{\partial [0, M]^2} F_c = M^2 = N,
        \end{equation*}
        where $n_{\pm}$ are the numbers of zeros of index $\pm 1$ inside $[0, M]^2$ respectively. We claim that it is always possible to make $n_- > 0$ for a non-Gaussian window, i.e., to force $F_c$ to behave anti-analytically around at least one zero. This, in turn, would mean that $n_+ + n_- = N + 2n_-$, which is the total number of zeros of $F_c$ inside $[0, M]^2$, is at least $N + 2$. That is exactly how we choose $z_1, \ldots, z_{N + 2}$.

    \subsection{Zero of negative index}
        It remains to clarify why for non-Gaussian windows we can always guarantee at least one zero of index $-1$. Note that the index is exactly the sign of the determinant of $dF_c$ as a linear operator from $\R^2$ to itself. The simplest way to make it negative is to choose $c \in \C^N$ such that $\partial_x F_c = 1$ and $\partial_y F_c = -i$ at a zero. For $z = 0$, let us consider a map
        \begin{equation*}
            c \in \C^N \mapsto A_M c = \left( F_c(0), \partial_x F_c(0), \partial_yF_c(0) \right) \in \C^3.
        \end{equation*}
        We want to find $c \in \C^N$ such that $A_M c = (0, 1, -i)$. Hence, it is sufficient to show that $A_M$ has rank $3$ for large $M$.
 
        The unique property of the Gaussian that limits the rank by $2$ is the following:
        \begin{lem} \label{lem: Gaussian = dependence}
            A window $g \in L^2(\R)$ has the form $Ce^{-at^2+bt}$ with $a, b, C \in \C$ and $\Re a > 0$ if and only if $g(t), tg(t)$ and $g'(t)$ are linearly dependent over $\C$, where the derivative $g'(t)$ is understood in the distributional sense.
        \end{lem}
        \begin{proof}
            For $g(t) = Ce^{-at^2+bt}$, clearly, $g(t), tg(t)$ and $g'(t)$ are linearly dependent.

            Now suppose $g(t), tg(t)$ and $g'(t)$ are linearly dependent. There is nothing to prove if $g = 0$. If $g \ne 0$, then $g(t)$ and $tg(t)$ are linearly independent. Thus, there exist $a, b \in \C$ such that $g'(t) = bg(t) - 2a t g(t)$ as distributions on $\R$. This implies that $(e^{at^2 - bt}g(t))' = 0$ as a distribution. We conclude that $g(t) = Ce^{-at^2 + bt}$ for some nonzero $C \in \C$. Finally, $g \in L^2(\R)$ implies $\Re a > 0$. 
        \end{proof}
        Let us return to the proof and clarify the relation between this lemma and the rank of $A_M$. Let us consider the image of the $k^{\text{th}}$ basis vector $e_{k} \in \C^N$ in $\C^3$. By direct computation, it is
        \begin{equation*}
            A_M e_k = \left( \sum_{l \in \Z} g \left( \frac k M + M l \right), \sum_{l \in \Z} g' \left( \frac k M + M l \right), - 2 \pi i \sum_{l \in \Z} \left( \frac k M + M l \right) g \left( \frac k M + M l \right) \right).
        \end{equation*}
        Let us see what happens to this image for $k_{t, M} = [tM]$ as $M$ tends to $\infty$. Since $g$ is Schwartz, we get
        \begin{equation} \label{eq: limit A_M image of e_k}
            A_M e_{k_{t, M}} \to \left( g(t), g'(t), - 2 \pi i \cdot t g(t) \right), \quad M \to \infty.
        \end{equation}
        Since the window $g$ is not of the Gaussian type, $g(t), tg(t)$ and $g'(t)$ are linearly independent. This means that there exist $t_1, t_2, t_3 \in \R$ such that $\left( g(t_j), t_jg(t_j), g'(t_j) \right)_{j = 1, 2, 3}$ span $\C^3$. Therefore, for all sufficiently large $M$, $A_M e_{k_{t_j, M}}$ span $\C^3$ and, hence, $A_M$ has rank $3$. 
        
\section{Proof of Theorem \ref{thrm: Not Gaussian -> Example}}
    In this section, let us modify the sketch to rigorously treat the case of a general window $g$ with a continuous Zak transform. 
    Since a general window $g$ need not belong to $M^1(\R)$, we will avoid \cite[Theorem 5.1]{grochenig2015deformation} and directly prove the failure of the frame inequalities \eqref{eq: frame ineq}. Nevertheless, the function $F_c$ remains the main point of the proof. After we define it for a general window, the proof proceeds in essentially the opposite order compared to the sketch. We first force a zero of negative index, then use the argument principle to obtain $N + 2$ distinct zeros for $F_c$, and finally show how this directly leads to $A = 0$ in the frame inequalities \eqref{eq: frame ineq}. 
    
    \subsection{Main function}
        We define $F_c$ directly by \eqref{eq: F_c definition} which can be expressed as 
        \begin{equation} \label{eq: F_c through ZakM}
            F_c(x,y) = \sum_{r = 0}^{N - 1} c_r e^{- 2 \pi i y r/M} Z_Mg(x + r/M, y),
        \end{equation}
        where 
        \begin{equation*}
            Z_Mg(s,t) = \sum_{l \in \Z} g(s + lM) e^{- 2 \pi i l M t} =  \frac{1}{M} \sum_{j = 0}^{M - 1} Zg(s, t + j/M).
        \end{equation*}
        In this way, the continuity of the Zak transform guarantees that $F_c$ is well-defined and continuous. Moreover, by continuity,
        \begin{equation} \label{eq: ZakM to g}
            Z_Mg(s,t) \to \int_{0}^{1} Zg(s, u)du = g(s), \quad M \to \infty, 
        \end{equation}
        uniformly for all $t$ and bounded $s$, which corresponds to the limit \eqref{eq: limit A_M image of e_k}.

        \subsection{Zero of negative index}
            For a general non-Gaussian window Lemma \ref{lem: Gaussian = dependence} can only be used in the distributional sense. For a test function $\f \in C^{\infty}_c(\R)$, put
            \begin{equation*}
                H_{\f}(x,y) = \int_{\R} \f(t) g(x + t) e^{- 2 \pi i y t} dt.
            \end{equation*}
            By Lemma \ref{lem: Gaussian = dependence}, we can find a test function $\f \in C^{\infty}_c(\R)$ such that
            \begin{equation*}
                \left( H_{\f}(0), \partial_x H_{\f}(0), \partial_y H_{\f}(0) \right) = (0, 1, -i).
            \end{equation*}
            In other words, $H_{\f}(z) = \bar z + o(z), \ z \to 0$.

            What we did in the sketch is we chose $\f$ to be three point masses at $t_{1, 2, 3}$ and then chose large $M$ and appropriate $(c_k)_{k \in \Z}$ in such a way that $F_c \approx H_{\f}$. We do essentially the same here. Let us consider
            \begin{equation*}
                c_r = \frac{1}{M} \sum_{l \in \Z} \f(r/M + lM), \quad 0 \le r \le N - 1.
            \end{equation*}
            In this way, by putting these coefficients in \eqref{eq: F_c through ZakM} and introducing $k = r + lM^2$, we obtain
            \begin{equation*}
                F_c(x,y) = \frac{1}{M} \sum_{k \in \Z} \f (k/M) e^{- 2 \pi  i y k / M} Z_Mg (x + k/M, y).
            \end{equation*}
            Since $\f$ is smooth and has compact support, from \eqref{eq: ZakM to g} we get that
            \begin{equation*}
                F_c(x,y) \to H_{\f}(x,y), \quad M \to \infty,
            \end{equation*}
            uniformly for bounded $x$ and $y$.

            Since $H_{\f}(z) = \bar z + o(z), \ z \to 0$, we can choose a small closed disc $D_{\f}$ around $0$ such that $\Delta_{\partial D_{\f}} \arg H_{\f} = - 2 \pi$. Thus, by uniform convergence, for sufficiently large $M$, 
            \begin{equation*}
                \frac{1}{2\pi} \Delta_{\partial D_{\f}} \arg F_c = - 1.
            \end{equation*}
            Moreover, for each such $M$, it remains true if we slightly perturb the coefficients $c \in \C^N$.

        \subsection{The argument principle}
            We claim that for sufficiently large $M$, there exist coefficients $c \in \C^N \setminus \{ 0 \}$ such that $F_c$ has at least $N + 2$ zeros distinct modulo $M \Z^2$.

            Suppose, for a contradiction, that this is not the case. This means that there are at most $N + 1$ distinct zeros modulo $M \Z^2$ for any nonzero $c \in \C^N$. For each nonzero $c \in \C^N$ we fix $Q$ to be a translate of the fundamental square $[0, M]^2$ that does not contain zeros on the boundary and such that $D_{\f} \subset Q$. Exactly as in the sketch, from the quasi-periodicity of $F_c$ \eqref{eq: F_c periodic}, it follows that 
            \begin{equation*}
                \frac{1}{2 \pi} \De \arg_{\partial Q} F_c = N.
            \end{equation*}
            Recall that the index of a zero is the winding $\frac{1}{2 \pi} \De \arg$ on a small counterclockwise circle around it. By the additivity of winding number, since $F_c$ is continuous with isolated zeros, we obtain
            \begin{equation} \label{eq: argument principle index}
                \sum_{\substack{p \in Q \\ F_c(p) = 0}} \ind_p F_c = N.
            \end{equation}
            Let us consider coefficients $c \in \C^N$ such that $F_c \ne 0$ on $\partial D_{\f}$ and $\sum_{p \in D_{\f}} \ind_{p} F_c = -1$.
            In the previous subsection we showed that, for any sufficiently large $M$, the set $U \subset \C^N$ of such coefficients $c \in \C^N$ is nonempty and open. 
            
            Let us choose coefficients $c^{\max} \in U$ in such a way that they maximize the number of zeros of nonzero index distinct modulo $M \Z^2$. This condition is our way to force the regularity of zeros. To prove that this is the case, we will need a simple topological lemma.
            \begin{lem} \label{lem: top lemma}
                Let $G$ be a continuous function on a closed disc $D$ that has a single zero $p$ of nonzero index $d$ in the interior of $D$ and does not vanish on $\partial D$. Suppose that for sufficiently small $w \in \C$ the function $G - w$ has finitely many zeros in $D$ and only one zero of nonzero index. Then $|d| = 1$.
            \end{lem}
            \begin{proof}
                Let us denote the zero of nonzero index of $G - w$ by $p(w)$. Let us fix a sufficiently small neighborhood of zero $W$ such that for $w \in W$, we have $\ind_{p(w)} (G - w) = \ind_p G = d$. 
                
                We claim that $p(w)$ is continuous for $w \in W$.
                For a $w_0 \in W$, let us fix an arbitrarily small disc $D_0$ around $p(w_0)$ that does not contain any other zeros of $G - w_0$. Then for small perturbations $w$ of $w_0$ we have $\frac{1}{2 \pi } \De \arg_{\partial D_0} (G - w) = d$, which means that $p(w) \in D_0$. 

                For small $\e > 0$, the loop $\g(\theta) = p(\e e^{i \theta})$ does not intersect $p$. Let us compute $\De \arg_{\g} G$. On one hand, $\De \arg_{\g} G = \De \arg_{[0 , 2 \pi]} \e e^{i \theta} = 2 \pi$. On the other hand, the loop $\g$ winds around $p$ some number of times $d' \in \Z$, and so
                \begin{equation*}
                    1 = \frac{1}{2 \pi} \De \arg_{\g} G = d d'.
                \end{equation*}
                This forces $d = \pm 1$.
            \end{proof}
            
            Let us return to the zeros of $F_c$. Let us choose nonintersecting closed discs $D_p \subset Q$ around the zeros of $F_c$ of nonzero index that do not contain other zeros.
            
            Note that since $g$ is continuous and nonzero, \eqref{eq: ZakM to g} implies that $Z_M(x + r/M, y), \ 0 \le r \le N - 1$ do not jointly vanish for sufficiently large $M$. On each $D_p$, let us choose $r_p$ such that $Z_M(x + r_p/M, y)$ does not vanish. On $D_p$, put
            \begin{equation*}
                G(x,y) = \frac{F_c(x,y) e^{2 \pi i y r_p/M}}{Z_M(x + r_p/M, y)}.
            \end{equation*}
            In this way, we can apply Lemma \ref{lem: top lemma} when we vary $c_r$. We conclude that $\ind_p F_{c^{\max}} = \pm 1$. Together with the existence of at least one zero of index $-1$, the argument principle \eqref{eq: argument principle index} implies that $F_{c^{\max}}$ has at least $N + 2$ zeros distinct modulo $M \Z^2$, in contradiction to our assumption.

            We conclude that for sufficiently large $M$, there are always coefficients $c \in \C^N \setminus \{ 0 \}$ such that $F_c$ has at least $N + 2$ zeros distinct modulo $M \Z^2$.

        \subsection{Failure of the lower frame inequality}
            The main idea is that we should approximate the measure $\mu_{\bar c}$ that yields $F_c$ in such a way to produce functions $f \in L^2(\R)$ that will guarantee $A = 0$ in \eqref{eq: frame ineq}:

            \begin{lem} \label{lem: frame bound fail}
                Let $z_1, \ldots, z_{m} \in \R^2$ be distinct modulo $M \Z^2$. Suppose that for
                \begin{equation*}                
                    \G = \bigcup_{j = 1}^{m} \left( -z_j + M \Z^2 \right)
                \end{equation*}
                $\cG(g, \G)$ has the lower frame constant $A > 0$. Then
                \begin{equation*}
                    MA \sum_{r = 0}^{N - 1} |c_r|^2 \le \sum_{j = 1}^{m} |F_c(z_j)|^2, \quad c \in \C^N.
                \end{equation*}
            \end{lem}
            It immediately follows that for sufficiently large $M$ our choice of $z_1, \ldots, z_{N + 2}$ as zeros of $F_c$ yields a non-frame. Therefore, it remains to prove this lemma.
            \begin{proof}
                Let us fix a small value $\e > 0$, $\e < 1/M$, and an integer $K \ge 1$. The functions that approximate $\mu_{\bar c}$ are
                \begin{equation*}
                    f_{\e, K}(t) = \frac{1}{\sqrt{\e (2K + 1)}} \sum_{l = -K}^{K} \sum_{r = 0}^{N - 1} \overline{c_r} \chi_{[0, \e]}(t - r/M - lM).
                \end{equation*}
                Since $\e < 1/M$, we have $\| f_{\e, K} \|^2_{L^2(\R)} = \sum_{r = 0}^{N - 1} |c_r|^2$.

                Fix $z = (x,y) \in \R^2$. We claim that
                \begin{equation} \label{eq: lem frame fail claim}
                    M \lim_{\e \to 0} \lim_{K \to \infty} \sum_{\l \in -z + M \Z^2} |V_g f_{\e, K}(\l)|^2 = |F_c(x,y)|^2.
                \end{equation}
                Taking the sum over $z_j, \ j = 1, \ldots, m$ and applying the lower frame inequality yields the desired estimate. Thus, we need to prove the claim \eqref{eq: lem frame fail claim}.

                We have
                \begin{equation*}
                    \sum_{\l \in -z + M \Z^2} |V_g f_{\e, K}(\l)|^2 = \sum_{a, b \in \Z} |V_g f_{\e, K}(-x + aM, -y + bM)|^2.    
                \end{equation*}
                Directly computing $\overline{V_g f_{\e, K}(-x + aM, -y + bM)}$, we obtain 
                \begin{equation*}
                    \frac{e^{- 2 \pi i y a M}}{\sqrt{\e(2K+1)}} \int_{0}^{\e} e^{2 \pi i b M s} e^{-2 \pi i y s} \sum_{\substack{|l| \le K \\ 0 \le r \le N - 1}} c_r e^{- 2 \pi i r y / M} g(s + x + r/M + (l-a)M) e^{- 2 \pi i y (l - a)  M} ds
                \end{equation*}
                
                Let us fix $a \in \Z$, and consider the sum over $b \in \Z$. Applying Parseval's identity on $[0, 1/M)$, we get
                \begin{align*}
                    \sum_{b \in \Z} |V_g f_{\e, K}(-x + aM, -y + bM)|^2 \\
                    = \frac{1}{M \e (2K + 1)} \int_{0}^{\e} \left| \sum_{\substack{|l| \le K \\ 0 \le r \le N - 1}} c_r e^{- 2 \pi i r y / M} g(s + x + r/M + (l-a)M) e^{- 2 \pi i y (l - a) M} \right|^2 ds.
                \end{align*}
                Note that 
                \begin{align*}
                    \sum_{a \in \Z} e^{2 \pi i a \theta } \sum_{|l| \le K} g(s + x + r/M + (l-a)M) e^{- 2 \pi i y (l - a) M} \\
                    = \left( \sum_{|l| \le K} e^{2 \pi i l \theta} \right) Z_Mg \left( s + x + r/M, y + \theta / M \right).
                \end{align*}
                Thus, when we sum over $a \in \Z$ and apply Parseval's identity over $[0, 1)$, we get that $\sum_{\l \in -z + M \Z^2} |V_g f_{\e, K}(\l)|^2$ is equal to
                \begin{equation*}
                    \frac{1}{M \e} \int_{0}^{\e} \int_{0}^{1} \frac{1}{2 K + 1} \left| \sum_{|l| \le K} e^{2 \pi i l \theta} \right|^2 \left| \sum_{r = 0}^{N - 1} c_r e^{- 2 \pi i r y / M} Z_Mg \left( s + x + r/M, y + \theta / M \right) \right|^2 d \theta ds.
                \end{equation*}
                We take the limit $K \to \infty$. Since $\frac{1}{2 K + 1} \left| \sum_{|l| \le K} e^{2 \pi i l \theta} \right|^2$ is the Fejér kernel, by the continuity of $Z_Mg$, we get
                \begin{equation*}
                     M \lim_{K \to \infty} \sum_{\l \in -z + M \Z^2} |V_g f_{\e, K}(\l)|^2 = \frac{1}{\e} \int_{0}^{\e} \left| \sum_{r = 0}^{N - 1} c_r e^{- 2 \pi i r y / M} Z_Mg \left( s + x + r/M, y \right) \right|^2 ds.
                \end{equation*}
                The expression under the integral \eqref{eq: F_c through ZakM} is exactly $F_c$, so that
                \begin{equation*}
                     M \lim_{K \to \infty} \sum_{\l \in -z + M \Z^2} |V_g f_{\e, K}(\l)|^2 = \frac{1}{\e} \int_{0}^{\e} \left|  F_c(x + s, y) \right|^2 ds \to |F_c(x, y)|^2, \quad \e \to 0,
                \end{equation*}
                by continuity of $F_c$, which is exactly the claim \eqref{eq: lem frame fail claim}.
            \end{proof}
    
    \printbibliography

@article{dai2024frame,
  title={Frame set for {Gabor} systems with {Haar} window},
  author={Dai, Xin-Rong and Zhu, Meng},
  journal={Appl. Comput. Harmon. Anal.},
  volume={71},
  eid={101655},
  year={2024},
  publisher={Elsevier}
}

@article{dai2016abc,
  author  = {Dai, Xin-Rong and Sun, Qiyu},
  title   = {The {$abc$}-problem for {Gabor} systems},
  journal = {Mem. Amer. Math. Soc.},
  volume  = {244},
  number  = {1152},
  year    = {2016},
  doi     = {10.1090/memo/1152}
}

@article{pont2026existence,
  title={On the existence problem of regular {Gabor} frames},
  author={{de Dios Pont}, Jaume and Liehr, Lukas and Taylor, Mitchell A},
  journal={arXiv preprint arXiv:2606.26052},
  year={2026}
}

@article{belov2023gabor,
  title={{Gabor} frames for rational functions},
  author={Belov, Yurii and Kulikov, Aleksei and Lyubarskii, Yurii},
  journal={Invent. Math.},
  volume={231},
  number={2},
  pages={431--466},
  year={2023},
  publisher={Springer}
}

@article{pont2026gabor,
  title={{Gabor} frames of totally positive functions: a complete characterization},
  author={{de Dios Pont}, Jaume and Gr{\"o}chenig, Karlheinz and Liehr, Lukas and Shafkulovska, Irina and Taylor, Mitchell A},
  journal={arXiv preprint arXiv:2608.04992},
  year={2026}
}

@article{grochenig2020sharp,
  title={Sharp results on sampling with derivatives in shift-invariant spaces and multi-window {Gabor} frames},
  author={Gr{\"o}chenig, Karlheinz and Romero, Jos{\'e} Luis and St{\"o}ckler, Joachim},
  journal={Constr. Approx.},
  volume={51},
  number={1},
  pages={1--25},
  year={2020},
  publisher={Springer}
}

@article{grochenig2018sampling,
  title={Sampling theorems for shift-invariant spaces, {Gabor} frames, and totally positive functions},
  author={Gr{\"o}chenig, Karlheinz and Romero, Jos{\'e} Luis and St{\"o}ckler, Joachim},
  journal={Invent. Math.},
  volume={211},
  number={3},
  pages={1119--1148},
  year={2018},
  publisher={Springer}
}

@article{gagnaire2026quantitative,
  title={Quantitative sampling inequalities and irregular {Gabor} frames with applications to the asymmetric hyperbolic secant},
  author={Gagnaire, Jules},
  journal={arXiv preprint arXiv:2612.03443},
  year={2026}
}

@article{BELOV2022101,
title = {Irregular {Gabor} frames of {Cauchy} kernels},
journal = {Appl. Comput. Harmon. Anal.},
volume = {57},
pages = {101-104},
year = {2022},
issn = {1063-5203},
doi = {https://doi.org/10.1016/j.acha.2021.11.001},
author = {Yurii Belov and Aleksei Kulikov and Yurii Lyubarskii}
}

@article{grochenig2020zeros,
  title={Zeros of the {Wigner} distribution and the short-time {Fourier} transform},
  author={Gr{\"o}chenig, Karlheinz and Jaming, Philippe and Malinnikova, Eugenia},
  journal={Rev. Mat. Complut.},
  volume={33},
  number={3},
  pages={723--744},
  year={2020},
  publisher={Springer}
}

@article{HypCh,
  title={Irregular sampling for hyperbolic secant type functions},
  author={Baranov, Anton and Belov, Yurii},
  journal={Adv. Math.},
  volume={458},
  eid = {109981},
  year={2024},
  publisher={Elsevier}
}

@article{ascensi2014dilation,
  title={Dilation of the {Weyl} symbol and {Balian--Low} theorem},
  author={Ascensi, Gerard and Feichtinger, Hans G and Kaiblinger, Norbert},
  journal={Trans. Amer. Math. Soc.},
  volume={366},
  number={7},
  pages={3865--3880},
  year={2014}
}

@book{grochenig2001foundations,
  title={Foundations of time-frequency analysis},
  author={Gr{\"o}chenig, Karlheinz},
  series    = {Applied and Numerical Harmonic Analysis},
  publisher = {Birkh{\"a}user},
  year      = {2001},
  isbn      = {978-0-8176-4022-4},
  doi       = {10.1007/978-1-4612-0003-1}
}

@article{jans,
    author = {Janssen, Strohmer},
    title = {Hyperbolic secants yield {Gabor} frames},
    journal = {Appl. Comput. Harmon. Anal.},
    year = {2002},
    volume = {12},
    pages={259--267}
}

@article{lyubarskii1992frames,
  title={Frames in the {Bargmann} space of entire functions},
  author={Lyubarskii, Yurii I},
  journal={Adv. Soviet Math.},
  volume={429},
  pages={107--113},
  year={1992}
}

@article{SeipBargFock,
  title={Density theorems for sampling and interpolation in the {Bargmann-Fock} space I},
  author={Seip, Kristian},
  journal={J. Reine Angew. Math.},
  volume={429},
  pages={91--106},
  year={1992},
}

@article{SeipBargFock2,
  title={Density theorems for sampling and interpolation in the {Bargmann-Fock} space II},
  author={Seip, Kristian and Wallst{\'e}n, Robert},
  journal={J. Reine Angew. Math.},
  volume={429},
  pages={107--114},
  year={1992}
}

@article{grochenig2015deformation,
  title={Deformation of {Gabor} systems},
  author={Gr{\"o}chenig, Karlheinz and Ortega-Cerd{\`a}, Joaquim and Romero, Jos{\'e} Luis},
  journal={Adv. Math.},
  volume={277},
  pages={388--425},
  year={2015},
  publisher={Elsevier}
}

@article{ulanovskii2026periodic,
  title={Periodic non-uniqueness sets for shift-invariant spaces and parity-based obstructions to the frame property for {Gabor} Systems},
  author={Ulanovskii, Alexander and Zlotnikov, Ilya},
  journal={arXiv preprint arXiv:2606.31450},
  year={2026}
}
        
\end{document}